\documentclass[11pt]{amsart}
\usepackage{amsmath,amssymb,amsbsy,amsfonts,amsthm,latexsym,
            amsopn,amstext,amsxtra,euscript,amscd,amsthm}

\newtheorem{lem}{Lemma}
\newtheorem{lemma}[lem]{Lemma}

\newtheorem{thm}{Theorem}
\newtheorem{theorem}[thm]{Theorem}

\newtheorem{conj}{Conjecture}
\newtheorem{conjecture}[conj]{Conjecture}

\def\\{\cr}
\def\({\left(}
\def\){\right)}
\def\[{\left[}
\def\]{\right]}
\def\<{\langle}
\def\>{\rangle}

\def\Q{{\mathbb Q}}

\begin{document}

\title{On Fibonacci triangles}


\date{\today}

\pagenumbering{arabic}

\author[A.~B\'erczes]{Attila~B\'erczes}
\address{Institute of Mathematics, University of Debrecen,\newline
\indent P. O. Box 400, H-4002 Debrecen, Hungary}
\email{berczesa@science.unideb.hu}

\author[L.~Hajdu]{Lajos~Hajdu}
\address{Institute of Mathematics, University of Debrecen,\newline
\indent P. O. Box 400, H-4002 Debrecen, Hungary \newline
\indent and HUN-REN DE Equations, Functions, Curves and their Applications Research Group}
\email{hajdul@science.unideb.hu}

\author[F.~Luca]{Florian~Luca}
\address{Mathematics Division, Stellenbosch University, Stellenbosch, South Africa\newline
\noindent Max Planck Institute for Software Systems, Saarbr\"ucken, Germany}
\email{fluca@sun.ac.za}

\author[I.~Pink]{Istv\'an~Pink}
\address{Institute of Mathematics, University of Debrecen,\newline
\indent P. O. Box 400, H-4002 Debrecen, Hungary}
\email{pinki@science.unideb.hu}

\author[L.~Szalay]{L\'aszl\'o~Szalay}
\address{Department of Mathematics, J. Selye University, Kom\'arno, Slovakia\newline
\noindent Institute of Basic Sciences, University of Sopron, Sopron, Hungary}
\email{szalay.laszlo@uni-sopron.hu}

\thanks{Research supported in part by the HUN-REN Hungarian Research Network and by the NKFIH grant 150284. This research was also supported in part by the Scientific Support Programme of the University of Debrecen. The third author started working  on this paper while visiting the University of Debrecen in the frame of the MTA Distinguished Guest Fellow Scientist Pogramme 2024 and finished while being supported by the 2024 ERC Synergy Grant DynAMiCs. The fifth author is supported by the Slovak Scientific Grant Agency VEGA 1/0493/25.}

\begin{abstract}
In this paper, we prove a result concerning Heron triangles with Fibonacci sides. Under the $abc$-conjecture, we show that there are only finitely many of them.
\end{abstract}

\maketitle

\section{Introduction and main results} \label{sec:introduction}

Let $(F_n)_{n \ge 0}$ be the Fibonacci sequence given by $F_0=0,~F_1=1$,
$$F_n=F_{n-1}+F_{n-2}\qquad {\text{\rm for all}}\qquad n \ge 2.$$
A Fibonacci triangle is a  triangle that has integral area and sides whose lengths are Fibonacci numbers. Fibonacci triangles were introduced by H. Harborth and A. Kemnitz \cite{HK}. They showed that $(5,5,8)$ is such a triangle and
that all other Fibonacci triangles must have the shape $(F_{n-k},F_n,F_n)$ for $2\le k<n$. In \cite{HKR}, it is shown that there is no such triangle with the property that $k\in \{1,2,3,4,5\}$. The authors of that paper describe computational evidence leading them to conjecture that there are no other Fibonacci triangles. We have confirmed by direct computation this conjecture for pairs $(n,k)$ with $n<10000$, $n-k<10000$ on an Intel(R) Xeon(R) W-2245 CPU @ 3.90GHz processor in less than 1 hour.

In this paper, partly depending on the $abc$-conjecture, we prove that there are only finitely many Fibonacci triangles. First we show that if $k$ is sufficiently small with respect to $n$ (namely, if $k<0.15n$), then the $abc$-conjecture implies that there are only finitely many Fibonacci triangles. From our Lemma \ref{n/3} it also follows, that there are no Fibonacci triangles if $m<\frac{n+5}{2}$.




\begin{theorem}\label{T_cond}
The $abc$-conjecture implies that there are only finitely many Fibonacci triangles $(F_{n-k},F_n,F_n)$ with $k<0.15n$.
\end{theorem}

Our second theorem provides unconditionally a finiteness result for the number of
Fibonacci-triangles in the remaining case $k\ge 0.15n$.

\begin{theorem}\label{T_uncond}
There are only finitely many Fibonacci triangles $(F_{n-k},F_n,F_n)$ with $k\ge 0.15n$.
\end{theorem}

Note that the above two theorems altogether cover all the possibilities, so they provide a conditional finiteness result for the number of Fibonacci triangles.

\section{Proof of Theorem \ref{T_cond}}

In the proof we shall use the following version of the $abc$-conjecture.

\begin{conjecture}\label{C_abc}
Let $a,b,c$ be coprime positive integers with $a+b=c$. Then we have
$$
c\ll_{\varepsilon} \left(\prod\limits_{p\mid abc} p \right)^{1+\varepsilon}.
$$
\end{conjecture}

\begin{proof}[Proof of Theorem \ref{T_cond}]
Let $m:=n-k$. Assume $k<0.15n$. Since the area is an integer, it follows that by denoting $h$ the size of the altitude opposing the side of length $F_m$, we have that the area $h\cdot F_m/2$ is an integer. Thus, $h$ is a rational number. But also
$$
h^2=F_n^2-(F_m/2)^2.
$$
If $F_m$ is odd, then $h^2=(4F_n^2-F_m^2)/4$ is a reduced fraction whose numerator is congruent to $-1\pmod 4$. Thus, ${\sqrt{4F_n^2-F_m^2}}$ cannot be the rational number $2h$. This shows that $F_m$ is even, so $h$ is an algebraic integer and a rational number, so an integer. Hence,
$$
h^2+(F_m/2)^2=F_n^2,
$$
so $(h,F_m/2,F_n)$ is a Pythagorean triple. It follows that there exist integers $D,a,b$ with $a$ and $b$ coprime and of different parities such that
\begin{equation}\label{eq:pit}
F_n=D(a^2+b^2)\quad {\text{\rm and}}\quad F_m/2\in \{2abD, D(a^2-b^2)\}.
\end{equation}
Clearly, $D=\gcd(F_n,F_m/2)\in \{\gcd(F_n,F_m),\gcd(F_n,F_m)/2\}$. Since
$$\gcd(F_n,F_m)=F_d,\quad {\text{\rm with}}\quad d=\gcd(n,m),
$$
it follows that $D\in \{F_d,F_d/2\}$. In particular, $d\mid k=n-m<0.15n$. So, we have
$$
\frac{F_n}{D}=a^2+b^2\quad {\text{\rm and}}\quad \frac{F_m}{2D}\in \{2ab,a^2-b^2\}.
$$
This shows that
$$
\frac{F_n}{D}+\frac{F_m}{2D}\in \{(a+b)^2,2a^2\}.
$$
Write the Binet formula
$$
F_u=\frac{\alpha^u-\beta^u}{\sqrt{5}}\quad {\text{\rm with}}\quad (\alpha,\beta)=\left(\frac{1+{\sqrt{5}}}{2},\frac{1-{\sqrt{5}}}{2}\right)
$$
valid for all  integers $u\ge 0$ with $u=n,m$ to get
$$
F_n+F_{m}/2=\frac{1}{2{\sqrt{5}}}\left((2\alpha^{n-m}+1)\alpha^m-(2\beta^{n-m}+1)\beta^m\right).
$$
Consider the integer
$$
U_{n,m}:=(2\alpha^{n-m}+1)\alpha^m+(2\beta^{n-m}+1)\beta^m.
$$
Algebraic manipulations show that
$$
U_{n,m}^2-20(F_n+F_m/2)^2=4(-1)^m(2\alpha^{n-m}+1)(2\beta^{n-m}+1):=V_{n,m}.
$$
The number on the right is, ignoring the factor $\pm 4$,
\begin{eqnarray*}
4(\alpha\beta)^{n-m}+2(\alpha^{n-m}+\beta^{n-m})+1 & = & 2L_{n-m}+1+4(-1)^{n-m}\\
& \in &  \{2L_{n-m}-3,2L_{n-m}+5\}.
\end{eqnarray*}
But $F_n+F_m/2=\delta Dx^2$, where $(\delta,x)\in \{(1,a+b),~(2,a)\}$. We thus get
$$
U_{n,m}^2-20\delta^2D^2x^4=V_{n,m}.
$$
Let $D_1:=\gcd(U_{n,m}^2,V_{n,m})$. Thus, $D_1\mid 20\delta^2 D^2x^4$ and
$$
\frac{U_{n,m}^2}{D_1}-\left(\frac{20\delta^2 D^2 x^4}{D_1}\right)=\frac{V_{n,m}}{D_1}.
$$
We apply Conjecture \ref{C_abc} to this last equation with some $\varepsilon>0$ getting
$$
\frac{U_{n,m}^2}{D_1}\ll_{\varepsilon} \left(\prod_{p\mid 20\delta D xU_{n,m}V_{n,m}} p\right)^{1+\varepsilon}.
$$
Now clearly
$$D_1\ll V_{n,m}\ll \alpha^{n-m}\ll \alpha^{0.15 n}.$$
Thus,
$$
U_{n,m}^2\ll_{\varepsilon} \left(\prod_{p\mid 20\delta D xU_{n,m}V_{n,m}} p\right)^{1+\varepsilon} D_1\ll_{\varepsilon} (DxU_{n,m})^{1+\varepsilon} \alpha^{0.15 n (2+\varepsilon)}.
$$
Note also that $D\mid F_d\ll \alpha^{d}\ll \alpha^{k}\ll\alpha^{0.15 n}$. Thus,
$$
U_{n,m}^{1-\varepsilon}\ll_{\varepsilon} x^{1+\varepsilon} \alpha^{0.15 n (3+2\varepsilon)}.
$$
As for $x$, we have that
$$
x^2\ll F_n+F_m/2\ll \alpha^{n},\qquad {\text{\rm therefore}}\qquad x\ll \alpha^{n/2}.
$$
Finally, clearly $U_{n,m}\gg \alpha^n$. So, we get
$$
\alpha^{n(1-\varepsilon)}\ll U_{n,m}^{1-\varepsilon}\ll_{\varepsilon} x^{1+\varepsilon} \alpha^{0.15 n (3+2\varepsilon)}
\ll_{\varepsilon} \alpha^{n\left(\frac{1+\varepsilon}{2}+0.15(3+2\varepsilon)\right)}.
$$
So,
$$
\alpha^{n (0.05-1.8\varepsilon)}\ll_\varepsilon 1.
$$
The exponent above is $0.032 \, n$ when $\varepsilon=0.01$. This bounds $n$, concluding the proof of Theorem \ref{T_cond}.

\end{proof}

\section{Proof of Theorem \ref{T_uncond}}

Put again $m:=n-k$. Then on one hand by $k\geq 0.15n$ we have $m\leq 0.85n$, and on the other hand the below lemma shows that $m$ is not very small with respect to $n$.

\begin{lemma}\label{n/3}
Assume that $F_m,F_n$ satisfy \eqref{eq:pit}. Then we have $m\ge \frac{n+5}{2}$.
\end{lemma}

\begin{proof}[Proof of Lemma \ref{n/3}]
We go back to formulas \eqref{eq:pit}. Since
$$
4F_n^2-F_m^2 =4h^2 \leq 4(F_n-1)^2, 
$$
so 
$$
F_m^2 \geq 4F_n-1
$$
which using the Binet-formula gives the desired estimate.
\end{proof}


The following lemma is the main core of the proof of Theorem \ref{T_uncond}.

\begin{lemma}\label{L_lineq}
Assume that $r_1,r_2\in \{0,1\}$ are fixed and there are infinitely many pairs $(n,m)$ of positive integers such that $n\equiv r_1\pmod 2,~m\equiv r_2\pmod 2$, $k=n-m\ge 0.15n$ and $F_m,F_n$ satisfy \eqref{eq:pit}.
Then there is a finite set ${\mathcal A}$ of triples $(A,B,C)$ of integers such that all but finitely many of the solutions $(n,m)$ satisfy $An+Bm=C$ for some $(A,B,C)\in {\mathcal A}$. Further, we have $1\leq A\le 12$ and $0<|B|\le 7$ with $A,B$ being coprime.
\end{lemma}

\begin{proof}[Proof of Lemma \ref{L_lineq}]
By \eqref{eq:pit} $F_m$ is clearly even and $F_n^2-(F_m/2)^2$ is a square, so we may write
\begin{equation}
\label{eq:Fbc}
h^2=F_n^2-(F_m/2)^2.
\end{equation}
Let $\zeta_1:=(-1)^{r_1},~\zeta_2:=(-1)^{r_2}$. We take square roots in \eqref{eq:Fbc} getting
$$
h=\frac{\alpha^{n}}{\sqrt{5}} {F_{r_1,r_2,n,m}(z)},
$$
where
$$
F_{r_1,r_2,n,m}(z):={\sqrt{\left(1-\frac{\zeta_1}{\alpha^{2n}}\right)^2-\left(\frac{1}{2\alpha^{n-m}}-\frac{\zeta_2}{2\alpha^{m+n}}\right)^2}}={\sqrt{1+z}},
$$
and
$$
z:=-\frac{1}{4\alpha^{2n-2m}}-\frac{2\zeta_1-\zeta_2/2}{\alpha^{2n}}-\frac{1}{4\alpha^{2n+2m}}+\frac{1}{\alpha^{4n}}.
$$
We expand $F_{r_1,r_2,n,m}(z)$ in Taylor series around the origin getting
\begin{eqnarray*}
F_{r_1,r_2,n,m}(z) & = & 1+\sum_{k\ge 1} \binom{1/2} k z^k\\
& = & 1+\sum_{k=1}^3 \binom{1/2}{k} z^k+\sum_{k\ge 4} \binom{1/2}{k} z^k\\
& = & S_1+S_2,
\end{eqnarray*}
where
$$
S_1:=1+\sum_{k=1}^3 \binom{1/2}{k} z^k\qquad {\text{\rm and}}\qquad S_2:=\sum_{k\ge 4} \binom{1/2}{k}z^k.
$$
Note that
$$
z=-\frac{1}{4\alpha^{2n-2m}}+O\left(\frac{1}{\alpha^{2n}}\right)=O\left(\frac{1}{\alpha^{0.3 n}}\right),
$$
since $k=n-m\ge 0.15 n$. Thus,
\begin{equation}
\label{eq:S2}
S_2=O(z^4)=O\left(\frac{1}{\alpha^{1.2n}}\right).
\end{equation}
A simple Maple calculation shows that
$$
S_1=\sum_{(A,B)\in H} c_{A,B}\frac{1}{\alpha^{An+Bm}},
$$
where
$$
H=\{(0,0),(2,-2),(2,0),(2,2),(4,-4),(4,-2),(4,0),(4,2),(4,4),
$$
$$
(6,-6),(6,-4),(6,-2),(6,0),(6,2),(6,4),(6,6),
$$
$$
(8,-4),(8-2),(8,0),(8,2),(8,4),(10,-2),(10,0),(10,2),(12,0)\}
$$
and the coefficients $c_{A,B}$ are non-zero rationals for $(A,B)\in H$, which can be given explicitly easily. It is easy to check that $c_{0,0}=1$, and $c_{2,-2}=-1/8$.

\medskip

We will apply the subspace theorem with the following data. We take ${\mathbb K}:={\mathbb Q}({\sqrt{5}})$. This is a real quadratic field with two infinite places $|{\bullet} |_{+}$ and $|{\bullet}|_{-}$ given by $|y|_{+}=|\sigma(y)|^{1/2}$ and $|y|_{-}=|\tau(y)|^{1/2}$, where $\sigma$ and $\tau$ are the two embeddings of ${\mathbb K}$ in ${\mathbb R}$ given by $\sigma({\sqrt{5}})={\sqrt{5}}$ and $\tau({\sqrt{5}})=-{\sqrt{5}}$, respectively. We take ${\mathcal S}=\{+,-\}$ to be the set consisting of the two infinite places of ${\mathbb K}$. We set
$$
H^*:=H\setminus\{(0,0)\},
$$
put $N:=|H^*|=24$, and write $(A_i,B_i)$ $(1\leq i\leq N)$ to be the pairs $(A,B)\in H^*$, with the choice $(A_1,B_1)=(2,0)$. Let
$$
{\bf x}:=(x_0,x_1,\ldots,x_{2N}).
$$
For $\varrho\in\{-1,1\}$ arbitrary but fixed, define the linear forms
$$
L_{0,+}^{(\varrho)}({\bf x})=x_0-\frac{1}{\sqrt{5}} \left(\varrho x_2+\sum_{i=1}^N c_{A_i,B_i} x_{2i-1}\right)
$$
and
$$
L_{0,-}^{(\varrho)}({\bf x})=x_0+\frac{1}{\sqrt{5}}\left(\varrho x_1+\sum_{i=1}^N c_{A_i,B_i} x_{2i}\right),
$$
and for $j=1,\ldots,2N$ set
$$
L_{j,+}({\bf x})=x_j\qquad {\text{\rm and}}\qquad L_{j,-}({\bf x})=x_j.
$$
We evaluate the double product
$$
|L_{0,+}^{(\varrho)}({\bf x})|_{+} |L_{0,-}^{(\varrho)}({\bf x})|_{-}\prod_{j=1}^{2N} |L_{j,+}({\bf x})|_{+} |L_{j,-}({\bf x})|_{-}
$$
in
$$
{\bf z}:=\left(h,\alpha^{n-(A_1n+B_1m)}, \beta^{n-(A_1n+B_1m)},\ldots,\alpha^{n-(A_N n+B_N m)},\beta^{n-(A_N n+B_N m)}\right),
$$
for the choice $\varrho=(-1)^n$, and from this point on we suppress the superscript $\varrho$. For $j\ge 1$, we have that
$$
|L_{j,+}({\bf z})|_{+} |L_{j,-}({\bf z})|_{-}=|\sigma(z_j)\cdot \tau(z_j)|^{1/2}=1.
$$
For $j=0$, we get that
\begin{eqnarray*}
|L_{0,+}({\bf z})|_+ |L_{0,-}({\bf z})|_{-} & = & \left|h-\frac{\alpha^n}{{\sqrt{5}}}\left(1+\sum_{i=1}^N c_{A_i,B_i} \alpha^{-(A_i n+B_i m)}\right)\right|\\
& = & O(|\alpha^n S_2|)=O\left(\frac{1}{\alpha^{0.2n}}\right),
\end{eqnarray*}
by \eqref{eq:S2}.
It is easy to bound the height
$$
H({\bf x})=\prod_{v\in M_{\mathbb K}}\max\{1,|x_0|_v,|x_1|_v,\ldots,|x_{2N}|_v\}
$$
for ${\bf x}={\bf z}$, where $M_{\mathbb K}$ is the set of places of ${\mathbb K}$. Namely, since
$$\max\{|z_j|_{+},|z_j|_{-}\}\le \alpha^{(|A_j-1|n+|B_j|m)/2}\le \alpha^{5.5n}\quad {\text{\rm for all}}\quad j\in \{1,\ldots,2N\},
$$
and $h\ll \alpha^n$, we get that
$$
H({\bf z})\ll |\alpha|^{11n}.
$$
So taking $\bf{x}=\bf{z}$ we obtain
\begin{equation}
\label{eq:dp}
\prod_{i=0}^{2N} |L_{j,+}({\bf x})|_{+} |L_{j,-}({\bf x})|_{-}\ll H({\bf x})^{-\delta},
\end{equation}
for large $n$ and $m$ with $\delta=1/55$ and some appropriate constant implied by the above $\ll$ symbol.

By Theorem 3.1.3 of \cite{egybook} (which is a reformulation of the main results of Schlickewei \cite{sch1977}) for any $\delta>0$, the set of solutions of the inequality
$$
\prod_{v\in \{+,-\}} \big| L_{0,v}({\bf x})\cdot \ldots\cdot L_{2N,v}({\bf x}) \big|_v\leq H({\bf x})^{-\delta},\qquad \mbox{in }{\bf x}\in O_{\mathbb K}^{2N+1}\setminus\{\overline{0}\}
$$
is contained in a union of finitely many proper linear subspaces of ${\mathbb K}^{2N+1}$.

Hence it follows that there exist only finitely many, say $M$ hyperplanes in ${\mathbb K}^{2N+1}$ containing the solutions ${\bf x}$ of the above inequality \eqref{eq:dp}. That is, there are nonzero vectors ${\bf c}^{(\lambda)}=(c_0^{(\lambda)},\ldots,c_{2N}^{(\lambda)})$ for $\lambda=1,\ldots, M$, such that any solution ${\bf x}$ of \eqref{eq:dp} satisfies
\begin{equation}
\label{eq:subspace}
\sum_{i=0}^{2N} c_i^{(\lambda)} x_i=0\quad {\text{\rm for~some}}\quad \lambda\in \{1,\ldots,M\}.
\end{equation}
Assume that our ${\bf x}$ satisfies one of the equations \eqref{eq:subspace}. We distinguish two cases.

\medskip

{\bf Case 1.} $c_0^{(\lambda)}=0$. This means that the unknown $x_0=h$ is not involved in \eqref{eq:subspace}. In this case, the only variables involved are $\alpha^{n-(A_i n+B_i m)}$ and $\beta^{n-(A_i n+B_i m)}$ for $i=1,\ldots, N$, so equation \eqref{eq:subspace} is a unit equation. By distinguishing cases corresponding to vanishing subsums of solutions, we may assume that this equation has at least two terms, and it is sufficient to consider solutions with non-vansihing subsums. Then the ratio of any two terms corresponding to any solution belongs to a finite set. The two terms can be either
$$
\alpha^{n-(A_in+B_im)}\quad {\text{\rm and}}\qquad \alpha^{n-(A_jn+B_jm)}\qquad {\text{\rm for~some}}~i\ne j,
$$
or
$$
\alpha^{n-(A_in+B_im)}\quad {\text{\rm and}}\quad \beta^{n-(A_jm+B_jm)}\qquad {\text{\rm for~some}}~i,~j.
$$
(By Galois conjugation, we may always assume that some $\alpha^{n-(A_in+B_im)}$ belongs to our solution for if it is $\beta^{n-(A_in+B_im)}$ we may conjugate the entire equation by the only nontrivial Galois automorphism of ${\mathbb K}$). The ratios of these pairs are
$$
\alpha^{(A_j-A_i)n+(B_j-B_i)m}\qquad {\text{\rm and}}\qquad \pm \alpha^{2n-(A_i+A_j)n-(B_i+B_j)m}.
$$
In both cases, the exponents are nontrivial linear forms in $n$ and $m$ in view of $(A_i,B_i)\ne (A_j,B_j)$, and $A_i+A_j>2$ for $(A_i,B_i),(A_j,B_j)\in H^*$.

In conclusion, in this case we have that there exists a finite set ${\mathcal A}$ of triples of integers $(A,B,C)$ not all zero such that all pairs $(n,m)$ satisfy $An+Bm=C$ for some $(A,B,C)\in {\mathcal A}$ with $(A,B)\in H'$, where
\begin{multline*}
H'=\{((A_j-A_i)/2,(B_j-B_i)/2):(A_i,B_i),(A_j,B_j)\in H^*,\ i<j\}\ \cup\\ \{((A_i+A_j-2)/2,(B_i+B_j)/2):(A_i,B_i),(A_j,B_j)\in H^*,\ i<j\}.
\end{multline*}
Note that both entries of the pairs in $H^*$ are even, and it is sufficient to include only one of the pairs $(u,v)$, $(-u,-v)$ in $H'$. The set $H'$ contains $92$ pairs $(u,v)$, with $0\leq u\leq 10$, $-5\leq v\leq 6$.

\medskip

{\bf Case 2.} $c_0^{(\lambda)}\ne 0$. In this case, we can express
\begin{equation}
\label{eq:t}
z_0=h=-\sum_{i=1}^{2N} (c_i^{(\lambda)}/c_0^{(\lambda)}) z_j
\end{equation}
using formula \eqref{eq:subspace} and insert this into
\begin{equation}
\label{eq:t1}
h^2=F_n^2-(F_m/2)^2.
\end{equation}
Now, observing that both entries of the pairs in $H^*$ are even, we see from \eqref{eq:t} that $h^2$ is a linear combination of monomials (of positive and negative degrees) in $(X,Y)=(\alpha^{2n},\alpha^{2m})$. The degree in $X$ is between $-11$ and $11$, and in $Y$ is between $-6$ and $6$. Call this polynomial $P(X,Y)$.
If the resulting relation is degenerate (that is, if the above formula holds identically for all $m$ and $n$), it then follows that
$$
4Y(X-\zeta_1)^2-X(Y-\zeta_2)^2=20XYP(X,Y)
$$
identically as polynomials, where $\zeta_1,\zeta_2\in\{-1,1\}$. However, a simple calculation reveals that it is not possible. Thus,
$$
R(X,Y):=20XYP(X,Y)-4Y(X-\zeta_1)^2+X(Y-\zeta_2)^2
$$
is not the zero polynomial. If it vanishes for infinitely many pairs of the form $(X,Y)=(\alpha^{2n},\alpha^{2m})$, then, by a result of Liardet \cite{Li} (see also \cite{Be}), it follows that $R(X,Y)$ is divisible by some monomial of the form $X^AY^B-c$ for some constant $c$. Note that for us $-10\le A\le 12$ and $-5\le B\le 7$. We may therefore assume that all but finitely many of the points of the form $(X,Y)=(\alpha^{2n},\alpha^{2m})$ for which $R(X,Y)$ vanishes are in fact zeros of $X^AY^B-c$ for some $(A,B,c)$. This gives $c=\alpha^C$ and $An+Bm=C$, as wanted.

Note that by our assumptions and Lemma \ref{n/3} we may suppose that $AB\neq 0$, since otherwise $n$ and $m$ come from a finite set which would be a contradiction.
Finally, after multiplying by $-1$ if necessary we may assume that $A>0$, and after dividing $A,B$ by $\gcd(A,B)$, also that $\gcd(A,B)=1$. This concludes the proof of Lemma \ref{L_lineq}.

\end{proof}

\begin{proof}[Proof of Theorem \ref{T_uncond}]

For the proof, we proceed by contradiction and assume that there exist infinitely many Fibonacci triangles $(F_{n-k},F_n,F_n)$ with $k\geq 0.15 n$. For each such triangle we have an equation of the type
\begin{equation}\label{eq:Fbc2}
h^2=F_n^2-(F_m/2)^2,
\end{equation}
where $k=n-m\ge 0.15n$ and $F_m$ is even. Since we are assuming infinitely many such solutions, we may assume that infinitely many of them have $n\equiv r_1\pmod 2$ and $m\equiv r_2\pmod 2$ fixed, where $r_1,r_2\in \{0,1\}$. As \eqref{eq:Fbc2} clearly implies \eqref{eq:pit}, Lemma \ref{L_lineq} implies that there exists a finite set ${\mathcal A}$ of triples $(A,B,C)$ of integers such that all but finitely many of the solutions $(n,m)$ satisfy
\begin{equation}\label{eq:lineq}
An+Bm=C
\end{equation}
for some $(A,B,C)\in {\mathcal A}$. Further, we have $1\leq A\le 12$ and $0<|B|\le 7$ with $A,B$ being coprime. This means that there exists
such a triple $(A,B,C)$ for which equation  \eqref{eq:lineq} has infinitely many solutions $m,n$ satisfying the assumptions of the theorem. Now we show that this leads to a contradiction. For this we distinguish two cases.

\medskip

\noindent{\bf The case $C=0$.}
Here, we have $An+Bm=0$. Observe that necessarily $B<0$, and setting $(A_1,B_1)=(A,-B)$ we get $m=A_1t$, $n=B_1t$. Since $1\le B_1\leq 7$ and $n>m$, we obtain that $1\leq A_1\le 6$. We now have $d=t$, so $D=F_t$ or $F_t/2$. So, we have
$$
\frac{F_{B_1t}}{F_t}=\delta (a^2+b^2),\quad \frac{F_{A_1t}}{2F_t}=\delta (2ab),~\delta(a^2-b^2),\qquad \delta\in \{1,2\}.
$$
Thus,
\begin{equation}
\label{ujjj}
\frac{F_{B_1t}}{F_t}+\frac{F_{A_1t}}{2F_t}=\square,~2\square.
\end{equation}
Put $X:=\alpha^t$, $r:=t$ and
$$
F(X):=\left(\frac{X^{B_1}-(-1)^{B_1r}X^{-B_1}}{X-(-1)^rX^{-1}}+\frac{X^{A_1}-(-1)^{A_1r} X^{-A_1}}{2(X-(-1)^r X^{-1})}\right)X^{B_1-1}.
$$
We see that $F$ is monic, its degree is $2B_1-2$ even, and zero is not a root of $F$. Further, observe that as $X=\alpha^t$, we have $X=\square,~\alpha\square$ in the ring of integers $O_K$ of the number field $K:=\Q(\sqrt{5})$. Thus by \eqref{ujjj}, the equation $XF(X)=\tau Y^2$ has infinitely many solutions in algebraic integers $X,Y$ from $O_K$, where $\tau=1,\alpha,2,2\alpha$. Hence, using a classical result of LeVeque \cite{Le} (see \cite{Br} for an effective version), we get that $F(x)$ is a full square in $K[x]$. We run a quick computation checking for which triples $(A_1,B_1,r)$ this holds with $1\le A_1<B_1\le 7$, $\gcd(A_1,B_1)=1$ and $r\in \{0,1\}$, and found none. This shows that the equation $An+Bm=0$ cannot have infinitely many solutions $m,n$ fulfilling the conditions of the theorem.

\medskip

\noindent{\bf The case $C\ne 0$.} Observe that if $B>0$, then $An+Bm=C$ can have at most finitely many solutions in non-negative integers $n,m$. So we may assume that $B<0$, and we set $(A_1,B_1):=(A,-B)$ again, as above. So, we get $A_1n-B_1m=C$. Let $(n^{(0)},m^{(0)})$ be a positive solution of this equation, with $0\leq n^{(0)}<B_1$. Since $(A_1,B_1,C)$ is fixed and we may also assume that $(n^{(0)},m^{(0)})$ is also fixed. Then we have $m=m^{(0)}+A_1t$ and $n=n^{(0)}+B_1t$ for some integer $t$ which may be assumed to be non-negative, since for large negative values of $t$, we get that $n$ and $m$ are negative. Let $d=\gcd(n,m)$; then in \eqref{eq:pit} we have $D=F_d$, $F_d/2$. Thus there are infinitely many positive integers $t$ for which
\begin{equation}
\label{ujje}
\frac{F_{n^{(0)}+A_1t}}{F_d}+\frac{F_{m^{(0)}+B_1t}}{2F_d}=\delta \square, 2\delta\square,\qquad \delta\in \{1,2\}.
\end{equation}
Since $d\mid C$ and $C\ne 0$, it follows that $d$ can take only finitely many values. So, we may assume that $d$ (and hence also $F_d$) is fixed. Let $X:=\alpha^t$, $Z:=\alpha^{m^{(0)}}$, $r:=A_1t$, $s:=m^{(0)}+B_1t$, $M_1:=\max\{A_1,B_1\}$, and
$$
G(X,Z):=\left(\alpha^{n^{(0)}}X^{A_1}-(-1)^r\beta^{n^{(0)}}X^{-A_1}+\frac{ZX^{B_1}-\frac{(-1)^s}{Z} X^{-B_1}}{2}\right)X^{M_1}Z.
$$
Using again that $X=\square,~\alpha\square$ in $O_K$, by \eqref{ujje} we obtain that for some non-zero $\nu\in O_K$, the equation
\begin{equation}
\label{gxz}
XG(X,Z)=\nu Y^2
\end{equation}
has infinitely many solutions in $X,Y\in O_K$. Observe that the degree of $G(X,Z)$ in $X$ is even, and $G(0,Z)$ is not zero. Thus, by \eqref{gxz}, the above mentioned classical result of LeVeque \cite{Le} yields that the polynomial $G(x,Z)$ for any fixed $Z$ must be of the shape $u(f(x))^2$ with some $u\in K$ and $f\in K[x]$. However, checking all the possibilities for $A_1,B_1,n^{(0)},r,s$, taking first the discriminant of $G(x,Z)$ in $x$ and then checking the factorization pattern of those for which it is zero, we obtain that this is never the case. Thus, our claim follows.
\end{proof}


\end{document}